\documentclass[11pt]{article}

\usepackage[margin=1in]{geometry}
\usepackage[T1]{fontenc}
\usepackage[utf8]{inputenc}
\usepackage{lmodern}
\usepackage{amsmath,amssymb,amsthm,mathtools}
\usepackage{graphicx,xcolor}
\usepackage{booktabs}
\usepackage{algorithm}
\usepackage{algpseudocode}
\usepackage{enumitem}
\usepackage{microtype}
\usepackage[section]{placeins}
\usepackage[hidelinks]{hyperref}
\usepackage{cite} % Automatically sorts and compresses citations like [1-3, 5]

\graphicspath{{figures/}}

\DeclareMathOperator*{\argmin}{arg\,min}
\DeclareMathOperator{\spec}{spec}
\newcommand{\dd}{\,\mathrm{d}}
\newcommand{\R}{\mathbb{R}}
\newcommand{\norm}[1]{\left\lVert#1\right\rVert}
\newcommand{\abs}[1]{\left\lvert#1\right\rvert}
\newcommand{\e}{\mathrm e}
\newcommand{\Pm}{\mathcal P}

\newtheorem{theorem}{Theorem}[section]
\newtheorem{proposition}[theorem]{Proposition}

\theoremstyle{remark}
\newtheorem{remark}[theorem]{Remark}

\title{Christoffel--Darboux Stabilized Polynomial Integrators}
\author{Xingjie Li\footnote{Department of Mathematics and Statistics, 
        University of North Carolina at Charlotte,
              {xli47@charlotte.edu}} 
                            \and Stephen J. Thomas
                            \footnote{Department of Computer Science and Engineering, Lehigh University, 
        {sjt223@lehigh.edu}}
                            }
\begin{document}
\maketitle

\begin{abstract}
We develop explicit polynomial propagators for large semidiscrete diffusion-dominated systems with a symmetric negative semidefinite linear term.
Classical Chebyshev-stabilized methods construct an integration polynomial for a complete spectral interval. We improve the construction by adding the information  obtained from a short, reusable Lanczos probe.  The associated Gaussian quadrature and Christoffel--Darboux kernel define an order-constrained polynomial approximation of exponential adapted to a vector-weighted spectral measure of the operator.  We add a safety penalty and prove monotonicity of the
accuracy--damping tradeoff and an order-preserving uniform bound on the whole interval.  We then develop a practical algorithm that selects the degree and the damping separately, which costs one matrix--vector product
per degree with no inner products computation.   For a numerical time integrator,  we prove a global error bound in terms of the computed one-step error indicator and derive polynomial approximations of the phi-functions for semi-linear problems as well. At equal degree and equal interval contractivity, the error is one to eight orders of magnitude smaller than that
of an interval-based projection when the spectrum is clustered, has gaps or
outliers, or carries rapidly decaying weights, however, there is no gain for broadly distributed weights.  For linear two-dimensional diffusion problems the proposed method
is cheaper than RKC2 and ROCK2 at higher accuracy.  For a semilinear test
problem the resulting second-order exponential scheme is stable, but competitive
with RKC2 and ROCK2 only for weak nonlinearity and moderate accuracy.
\end{abstract}

Gaussian quadrature; Christoffel--Darboux function; orthogonal polynomials.


\section{Introduction}
\label{sec:introduction}
Spatial discretization of a diffusion-dominated PDE produces a large stiff system
$y'=Ay+G(t,y)$ whose linear part has its spectrum on, or close to, the negative
real axis.  Explicit time stepping is attractive for such systems because it needs
only products with $A$, but the step size of a standard explicit method is limited
by the spectral radius.  Stabilized explicit Runge--Kutta methods remove most of
this restriction.  The Runge--Kutta--Chebyshev (RKC) and orthogonal
Runge--Kutta--Chebyshev (ROCK) methods use stability polynomials whose
negative-real stability interval has length $\mathcal O(s^2)$ for $s$ stages,
together with three-term recurrences that keep the internal stages stable; see,
e.g.,
\cite{vanDerHouwenSommeijer1980,SommeijerShampineVerwer1998,AbdulleMedovikov2001,VerwerSommeijerHundsdorfer2004,benninghoff2025second,almuslimani2026explicit}.
The only spectral information they require is an upper bound $\Lambda$ of the
spectral radius.  The polynomial is therefore designed for the whole interval
$[-\Lambda,0]$ and ignores gaps, clusters, and the spectral content of the vector
that is actually propagated.  In particular, additional stages enlarge the
stability interval but do not improve the approximation of $e^{z}$ inside it.

Two other families of methods aim at accuracy.  Polynomial approximations of the
matrix exponential on a spectral interval, such as Chebyshev expansions
\cite{TalEzerKosloff1984}, interpolation at Leja points
\cite{CaliariVianelloBergamaschi2004}, and scaled Taylor polynomials
\cite{AlMohyHigham2011}, spend every degree on accuracy and need no inner
products, but they still treat every point of the interval alike.  Krylov subspace
methods adapt automatically to the spectrum and to the vector
\cite{GallopoulosSaad1992,HochbruckLubich1997}; in exchange, every action requires
a new orthogonalization, with its inner products, global reductions, and storage
of the basis.

This paper studies a middle ground between these families: a short Lanczos run on
a representative vector is used once, as a \emph{probe}.  Its Jacobi matrix defines
a Gaussian quadrature rule for the spectral measure of the operator weighted by
the probe vector, and the corresponding orthogonal polynomials define a
least-squares approximation of $e^{z}$ that is accurate where this measure has nonzero
mass.  Imposing the linear order conditions of a time integrator as constraints
leads to an explicit formula in terms of the Christoffel--Darboux (CD) kernel.
All subsequent actions use a fixed recurrence with one product per degree and no
inner products, for any step size, since the probe data are independent of $h$.

Measure adaptation alone does not give a robust integrator.  A polynomial that is
accurate on a disconnected spectral support may be very large in an empty gap, and
a single probe may underweight modes that matter for another vector.  We therefore
retain the spectral enclosure $[-\Lambda,0]$ as a safeguard: a penalty on the
scaled interval $I_h:=[-h\Lambda,0]$ limits the size of the polynomial, and
contractivity on the interval is checked before a polynomial is accepted.  The
measured fit targets accuracy; the interval penalty limits amplification under
spectral drift or probe mismatch.

The contributions of the paper are as follows.
\begin{enumerate}
\item We formulate the order-constrained CD projection on the Lanczos--Gauss
measure and give its coefficients and kernel representation in closed form.
\item We prove an exact discrete error decomposition, a transfer estimate from the
Gauss measure to the probe vector, and a transfer bound to other vectors.  For a
slow band and a stiff cluster we prove an explicit \textit{a priori} bound whose
degree requirement does not depend on the length of the spectral interval, in
contrast with the square-root law of classical methods.
\item We introduce an interval safety penalty and prove monotonicity of the
accuracy--damping tradeoff and a uniform bound that preserves the order
conditions.
\item We give a practical algorithm that selects the degree and the damping, checks
interval contractivity, and applies the polynomial by a matrix Clenshaw
recurrence.  We prove a global error bound for the time-stepping scheme with a
single probe from the initial state, and derive $\phi$-polynomials from the
accepted propagator for semilinear problems.
\item We compare the method with an interval-based projection, RKC2 and ROCK2 on
model spectra, linear diffusion problems and a semilinear problem, and identify
where each is preferable.
\end{enumerate}
We emphasize that the proposed method does not enlarge the stability interval of RKC2 or ROCK2; the gain is in accuracy at a fixed degree, and it is of practical interest mainly when the probe
is reused for several step sizes, output times, or multiple related initial states.

This manuscript is organized as follows: Section~\ref{sec:model-rkc} formulates the problem and reviews Chebyshev stabilization as well as the Lanczos--Gauss quadrature correspondence.
Sections~\ref{sec:measure-adapted-polynomial} and~\ref{sec:adaptive-damping}
develop the order-constrained projection and the damping.
Section~\ref{sec:prac-adaptive-damping} provides the algorithm, the global error bound of time integrator and
the induced polynomial approximations of $\phi$-functions. Section~\ref{sec:numerical-experiments} focus the numerical experiments and their settings, and Section~\ref{sec:conclusions} provide the conclusion and discussion on the proposed method compared with RKC2 and ROCK2.

\section{Preliminaries}
\label{sec:model-rkc}

\subsection{Problem setting and Chebyshev stabilization}
\label{sec:semidiscrete}

We consider a diffusion--reaction equation on a bounded domain
$\Omega\subset\R^d$,
\begin{equation}
  \partial_t u
  =\nabla\!\cdot\!\bigl(D(x)\nabla u\bigr)-\kappa(x)u
   +g(t,u)+s(x,t),
  \qquad x\in\Omega,
  \label{eq:pde-model}
\end{equation}
where $D(x)$ is uniformly positive definite, $\kappa(x)\ge0$, and the boundary
conditions are such that the linear diffusion--reaction operator is dissipative.
A symmetric finite-difference discretization leads to a semidiscrete system
$y'(t)=Ay(t)+G(t,y(t))$, $y(0)=y_0$, with
\begin{equation}
  A=A^\top \preceq0,
  \qquad \spec(A)\subset[-\Lambda,0].
  \label{eq:spectr_A}
\end{equation}
A finite-element discretization $My'=Ky+F(t,y)$ with $M=M^\top\succ0$ and
$K=K^\top\preceq0$ takes the same form in the variable $M^{1/2}y$.  For a step
size $h>0$ we write $z=h\lambda$ and denote the scaled interval by
$I_h:=[-h\Lambda,0]$.

The homogeneous problem $y'=Ay$ has the exact step $y(t+h)=\exp(hA)y(t)$.
Exponential integrators for the semilinear problem additionally require the
actions of $\phi_j(hA)$, where $\phi_j(z)=\sum_{r=0}^{\infty}z^r/(r+j)!$, so that
$\phi_1(z)=(e^{z}-1)/z$ and $\phi_2(z)=(\phi_1(z)-1)/z$; see
\cite{LawsonThomasZahar1997,HundsdorferVerwer2003,HochbruckOstermann2010}.  We
focus on polynomial approximations of $e^{z}$ for the stiff linear part.  An
extension to semilinear problems through $\phi$-polynomials induced by the
propagator is given in Section~\ref{sec:induced-phi} and tested in
Section~\ref{sec:partC}.

For the scalar test equation $y'=\lambda y$, an explicit $s$-stage Runge--Kutta
method has an amplification polynomial $R_s$ of degree $s$, with
$y_{n+1}=R_s(h\lambda)y_n$.  Linear consistency of order $p$ means
$R_s(z)=e^{z}+\mathcal O(z^{p+1})$ as $z\to0$, that is, $R_s^{(\ell)}(0)=1$ for
$0\le\ell\le p$ \cite{HairerNorsettWanner1993,HairerWanner1996}.
Chebyshev-stabilized Runge--Kutta methods
\cite{vanDerHouwenSommeijer1980,verwer1990convergence} choose $R_s$ from shifted
and damped Chebyshev polynomials so that $\abs{R_s}\le1$ on a negative real
interval of length $c_p s^2+\mathcal O(1)$.  A problem satisfying
\eqref{eq:spectr_A} can therefore be advanced with
$s\asymp\sqrt{h\Lambda/c_p}$ stages.  The second-order methods RKC2 and ROCK2,
their damping and their three-term recurrences are developed in
\cite{SommeijerShampineVerwer1998,AbdulleMedovikov2001}.  This type of interval
construction is robust, but it treats every point of $[-\Lambda,0]$ as equally
relevant.

\subsection{Lanczos recurrence and the spectral measure}
\label{sec:lanczos-measure-review}
Let $v\in\R^n$ be a unit probe vector.  The symmetric Lanczos recurrence is, with
$q_{-1}=0$, $q_0=v$ and $\beta_{-1}=0$,
\begin{equation}
  \alpha_k=q_k^\top Aq_k,\qquad
  \beta_k q_{k+1}
  =(A-\alpha_k I)q_k-\beta_{k-1}q_{k-1},
  \qquad k=0,1,\ldots .
  \label{eq:lanczos-recurr}
\end{equation}
After $m$ steps, $Q_m=[q_0,\ldots,q_{m-1}]$ satisfies $Q_m^\top AQ_m=T_m$, where
$T_m$ is symmetric tridiagonal with diagonal entries $\alpha_k$ and off-diagonal
entries $\beta_k$.  In finite precision the recurrence is run with full
reorthogonalization \cite{Parlett1998} up to a prescribed maximal length $m_p$,
and it is stopped earlier if $\beta_k$ falls below a tolerance $\tau_{\rm br}$
relative to $\norm{Aq_k}_2$ and the current entries of $T_m$; $m$ denotes the
attained length.

Let $\nu_1,\ldots,\nu_r\in[-\Lambda,0]$ be the distinct eigenvalues of $A$ and
$A=\sum_{j=1}^{r}\nu_j\Pi_j$ the decomposition into eigenspaces.  The pair
$(A,v)$ defines the spectral measure
\[
  \dd\mu_v(\lambda)=\sum_{j=1}^{r}\norm{\Pi_jv}_2^2\,\delta(\lambda-\nu_j),
\]
and for any polynomial $p$,
\begin{equation}
  v^\top p(A)v=\int p(\lambda)\,\dd\mu_v(\lambda).
  \label{eq:spectr-measure}
\end{equation}
The orthonormal polynomials $p_k$ of $\mu_v$ satisfy
\begin{equation}
  \beta_kp_{k+1}(\lambda)
  =(\lambda-\alpha_k)p_k(\lambda)
  -\beta_{k-1}p_{k-1}(\lambda),
  \qquad p_{-1}=0,\quad p_0=1,
  \label{eq:stieltjes-recurr}
\end{equation}
with the same coefficients as in \eqref{eq:lanczos-recurr}, and $q_k=p_k(A)v$;
see \cite{nevai1986geza,Parlett1998,Gautschi2004,GolubMeurant2010,freud2014orthogonal}.

For a step size $h>0$, let $\mu_{v,h}$ be the push-forward of $\mu_v$ under
$\lambda\mapsto z=h\lambda$.  Its orthonormal polynomials are
$\pi_k^{(h)}(z)=p_k(z/h)$, with Jacobi coefficients $h\alpha_k$ and $h\beta_k$.
In particular,
\begin{equation}
  \pi_k^{(h)}(hA)v=p_k(A)v=q_k.
  \label{eq:scaled-recurr}
\end{equation}
Hence one probe of $A$ can be reused for every step size $h$.  The probe vector
determines which spectral components receive weight; a natural choice is the
normalized state $v=y(t)/\norm{y(t)}_2$, and Section~\ref{sec:probe-accuracy}
quantifies the effect of the choice.

\subsection{Gauss quadrature and the Christoffel--Darboux kernel}
\label{sec:gauss-cd-review}
Let $T_m=S\Theta S^\top$ with $\Theta=\operatorname{diag}(\theta_1,\ldots,\theta_m)$
and $S=[s_1,\ldots,s_m]$ orthogonal, and let $e_1$ be the first coordinate vector
of $\R^m$.  By the Golub--Welsch theorem
\cite{GolubWelsch1969,Gautschi2004,GolubMeurant2010}, the $\theta_j$ are the
nodes of the $m$-point Gauss rule for $\mu_v$,
\begin{equation}
  \int r(\lambda)\,\dd\mu_v(\lambda)
  =\sum_{j=1}^m w_jr(\theta_j),
  \qquad r\in\Pm_{2m-1},
  \label{eq:gauss-exactness}
\end{equation}
with Gauss weights $w_j=(e_1^\top s_j)^2>0$, $\sum_{j}w_j=1$.  At step size $h$ the
nodes are $z_j=h\theta_j$ and the weights are unchanged; we denote the resulting
Gauss measure by $\dd\mu_{m,h}(z)=\sum_{j=1}^m w_j\delta(z-z_j)$.

For $0\le s\le m-1$, the Christoffel--Darboux (CD) kernel of $\mu_{v,h}$ is
\begin{equation*}
  K_s^{(h)}(z,t)
  =\sum_{k=0}^s\pi_k^{(h)}(z)\pi_k^{(h)}(t).
\end{equation*}
It is the reproducing kernel of $\Pm_s$ in $L^2(\mu_{v,h})$, so that
\cite{Szego1975,Gautschi2004}
\[
  \abs{q(z)}^2\le K_s^{(h)}(z,z)\,\norm{q}_{L^2(\mu_{v,h})}^2
  \qquad\hbox{for every } q\in\Pm_s .
\]  A large value of $K_s^{(h)}(z,z)$,
which occurs where $\mu_{v,h}$ has little mass near $z$, means that the measured
norm only weakly controls the value at $z$, that is, a polynomial with a small measured
error may be large there.  This motivates the interval safeguard proposed in 
Section~\ref{sec:adaptive-damping}.

In practice $\Lambda$ is not known.  The Ritz values $\theta_j$ lie in the convex
hull of $\spec(A)$ \cite{paige1995approximate}, so
$\max_j\abs{\theta_j}$ is only a lower bound of $\Lambda$; a verified bound is
obtained, for example, from Gershgorin's theorem \cite{varga2011gervsgorin}.

\section{Order-constrained, measure-adapted polynomial propagator}
\label{sec:measure-adapted-polynomial}

\subsection{Discrete projection on the Gauss measure}
\label{sec:discrete-projection-new}
Fix $h>0$, let $f$ be the target function on $I_h$, and let
$\mathbf f=(f(z_1),\ldots,f(z_m))^\top$.  For $s\le m-1$ define
$\Phi\in\R^{m\times(s+1)}$ and $W\in\R^{m\times m}$ by
\begin{equation*}
  \Phi_{jk}=\pi_k^{(h)}(z_j),
  \qquad 1\le j\le m,\quad 0\le k\le s,
  \qquad W=\operatorname{diag}(w_1,\ldots,w_m).
\end{equation*}
Gauss exactness \eqref{eq:gauss-exactness} gives $\Phi^\top W\Phi=I_{s+1}$.
Hence the unconstrained projection of $f$ onto $\Pm_s$ in $L^2(\mu_{m,h})$ is
\cite{Szego1975,Gautschi2004,lasserre2022christoffel}
\begin{equation}
  \widehat c=\Phi^\top W\mathbf f,
  \qquad
  \widehat P_s(z)
  =\sum_{k=0}^s\widehat c_k\pi_k^{(h)}(z)
  =\sum_{j=1}^m w_jf(z_j)K_s^{(h)}(z,z_j).
  \label{eq:unconstrained-cd-project}
\end{equation}
We impose the linear consistency of order $p$ and denote the set of admissible
polynomials by
\begin{equation*}
  \mathcal A_{s,p}(f)
  =\left\{P\in\Pm_s:
    P^{(\ell)}(0)=f^{(\ell)}(0),\quad 0\le\ell\le p
   \right\},
  \quad s\ge p.
\end{equation*}
In the basis $\pi_0^{(h)},\ldots,\pi_s^{(h)}$ the constraints read $Cc=d$ with
$C\in\R^{(p+1)\times(s+1)}$ and $d\in\R^{p+1}$,
\begin{equation*}
  C_{\ell k}=\left.\frac{\dd^\ell}{\dd z^\ell}
                    \pi_k^{(h)}(z)\right|_{z=0},
  \qquad
  d_\ell=f^{(\ell)}(0),
  \quad 0\le\ell\le p,
\end{equation*}
and $d_\ell=1$ for $f(z)=e^{z}$.  The derivative functionals are linearly
independent on $\Pm_s$, so $C$ has full row rank.
In the next theorem, we derive the expression of order constrained polynomial.
\begin{theorem}
\label{thm:constrained-cd-proj}
The problem
\begin{equation*}
  R_{s,p}
  =\argmin_{P\in\mathcal A_{s,p}(f)}
       \norm{P-f}_{L^2(\mu_{m,h})}^2
\end{equation*}
has a unique solution.  Its coefficient vector in the basis
$\pi_0^{(h)},\ldots,\pi_s^{(h)}$ is
\begin{equation}
  c_*
  =\widehat c-C^\top(CC^\top)^{-1}(C\widehat c-d),
  \label{eq:constrained-coeff-formula}
\end{equation}
and
\begin{equation}
  R_{s,p}(z)
  =\sum_{j=1}^m w_jf(z_j)K_s^{(h)}(z,z_j)
   -q_s(z)^\top(CC^\top)^{-1}(C\widehat c-d),
  \label{eq:constrained-kernel-formula}
\end{equation}
where $[q_s(z)]_\ell=\partial_t^\ell K_s^{(h)}(t,z)|_{t=0}$, $0\le\ell\le p$.  The
first term is the unconstrained CD projection and the second is the correction
due to the linear consistency of order conditions.
\end{theorem}
\begin{proof}
By $\Phi^\top W\Phi=I_{s+1}$, the objective equals $\norm{c-\widehat c}_2^2$ up to
a constant, so $c_*$ is the Euclidean projection of $\widehat c$ onto
$\{c:Cc=d\}$, which is \eqref{eq:constrained-coeff-formula} because $C$ has full
row rank; inserting $c_*$ into the expansion and using
\eqref{eq:unconstrained-cd-project} gives \eqref{eq:constrained-kernel-formula}.
 
\end{proof}
Next, we give \textit{a posteriori} error estimate of the projected polynomial $R_{s,p}(z)$.
\begin{theorem}
\label{thm:constrained-tail-decomp}
Let $\widehat c_k$, $0\le k\le m-1$, be the coefficients
\eqref{eq:unconstrained-cd-project} of full degree, and let $R_{s,p}$ be the
constrained projection of degree $s\le m-1$.  Then
\begin{equation}
  \norm{f-R_{s,p}}_{L^2(\mu_{m,h})}^2
  =\sum_{k=s+1}^{m-1}\abs{\widehat c_k}^2
   +(C\widehat c_{0:s}-d)^\top(CC^\top)^{-1}
     (C\widehat c_{0:s}-d).
  \label{eq:exact-tail-order-decomposition}
\end{equation}
The first term is the degree truncation and the second is due to enforcing
linear consistency of order $p$.
\end{theorem}
\begin{proof}
The values of $f$ at the $m$ Gauss nodes have an exact expansion in
$\pi_0^{(h)},\ldots,\pi_{m-1}^{(h)}$, and orthogonality separates the truncated
tail $\widehat c_{s+1:m-1}$ from the correction $c_*-\widehat c_{0:s}$.  By
\eqref{eq:constrained-coeff-formula}, the squared norm of the correction is
the second term of \eqref{eq:exact-tail-order-decomposition}.
 
\end{proof}
Theorem~\ref{thm:constrained-tail-decomp} provides a computable degree
indicator, provided that the probe length $m$ is large enough for the coefficient
tail beyond degree $s$ to be observed.  The error is measured in the Gauss measure
$\mu_{m,h}$.  The next result relates the error to the spectral measure $\mu_{v,h}$ of
the probe and isolates the contribution of the  Gauss quadrature.
%%%
\begin{theorem}
\label{thm:gauss-spectral-transfer}
Let $P\in\Pm_s$ and $g(z):=\abs{f(z)-P(z)}^2$, and suppose that $g$ is continuous
on $I_h$.  Then
\begin{equation}
  \left|
  \norm{(f(hA)-P(hA))v}_2^2
  -\norm{f-P}_{L^2(\mu_{m,h})}^2
  \right|
  \le
  2\inf_{q\in\Pm_{2m-1}}
     \norm{g-q}_{L^\infty(I_h)}.
  \label{eq:gauss-vector-error-transfer}
\end{equation}
\end{theorem}
\begin{proof}
By using \eqref{eq:spectr-measure}, we have $\norm{(f(hA)-P(hA))v}_2^2=\int g\,\dd\mu_{v,h}$.
For any $q\in\Pm_{2m-1}$, \eqref{eq:gauss-exactness} gives
$\int q\,\dd\mu_{v,h}=\int q\,\dd\mu_{m,h}$, and both measures have unit mass and
support in $I_h$, so we have
\begin{align*}
  \Bigl|\int g\,\dd\mu_{v,h}-\int g\,\dd\mu_{m,h}\Bigr|
  &\le\int\abs{g-q}\,\dd\mu_{v,h}+\int\abs{g-q}\,\dd\mu_{m,h}\\
  &\le2\norm{g-q}_{L^\infty(I_h)}.
\end{align*}
 
\end{proof}
Note that the right-hand side of \eqref{eq:gauss-vector-error-transfer} decreases rapidly
with $m$, so the Gauss-measured error is a reliable proxy for the probe-vector
error once the probe is long enough.  However, it is a uniform norm on the whole interval $I_h$, including spectral gaps where the undamped projection $R_{s,p}$ may be very large.  This motive us to damp $R_{s,p}$ on $I_h$. 
\begin{remark}[Krylov equivalence]
\label{cor:full-degree-krylov}
For $s=m-1$ and without order constraints, the projection
\eqref{eq:unconstrained-cd-project} interpolates $f$ at the nodes $z_j$.  Since
$P(hA)v=Q_mP(hT_m)e_1$ for every $P\in\Pm_{m-1}$ by \eqref{eq:scaled-recurr}, it thus
reproduces the Lanczos approximation $Q_mf(hT_m)e_1$ of $f(hA)v$
\cite{GallopoulosSaad1992,HochbruckLubich1997}, which serves as a reference solution in 
Section~\ref{sec:partB}.
\end{remark}

\subsection{Transfer from the probe to other vectors}
\label{sec:probe-accuracy}
For a given unit vector $b$, let $\mu_{b,h}$ denote the scaled spectral measure based on
$(A,b)$.  By \eqref{eq:spectr-measure} we have (see \cite{Higham2008,GolubMeurant2010})
\begin{equation}
  \norm{f(hA)\,b-P(hA)\,b}_2
  =\norm{f-P}_{L^2(\mu_{b,h})},
  \label{eq:exact-vector-error-measure}
\end{equation}
When the probe vector is representative of the vectors encountered in the time integration, the spectral measured error is aligned with the actual function-vector action error. Next, we quantify the impact of probing vectors on errors.
\begin{theorem}
\label{thm:probe-transfer}
Let $v$ and $b$ be unit vectors with $\Pi_jb=0$ whenever $\Pi_jv=0$, and define
\begin{equation*}
  \Gamma(b\mid v)
  =\max_{j:\,\norm{\Pi_jv}_2>0}
     \frac{\norm{\Pi_jb}_2}{\norm{\Pi_jv}_2}.
\end{equation*}
Then for every function $f$ defined on $h\spec(A)$ and every polynomial $P$,
\begin{equation}
  \norm{(f(hA)\,b-P(hA)\, b}_2
  \le \Gamma(b\mid v)
      \norm{f-P}_{L^2(\mu_{v,h})}.
  \label{eq:probe-transfer-bound}
\end{equation}
\end{theorem}
\begin{proof}
With $a_j=f(h\nu_j)-P(h\nu_j)$, we get from \eqref{eq:exact-vector-error-measure} that
\begin{align*}
  \norm{f(hA)\,b-P(hA)\,b}_2^2&=\sum_{j}\abs{a_j}^2\norm{\Pi_jb}_2^2
  \le\Gamma(b\mid v)^2\sum_{j}\abs{a_j}^2\norm{\Pi_jv}_2^2\\
  &=\Gamma(b\mid v)^2\norm{f-P}_{L^2(\mu_{v,h})}^2 .
\end{align*}
 
\end{proof}
Theorems~\ref{thm:constrained-tail-decomp},
\ref{thm:gauss-spectral-transfer} and~\ref{thm:probe-transfer} link the
computable indicator \eqref{eq:exact-tail-order-decomposition} to the function-vector action error. The first two control the error for the probe vector, and
\eqref{eq:probe-transfer-bound} transfers it to another vector at the price of
the factor $\Gamma(b\mid v)$.  A single probe  $v$ may underweight spectral components
that matter for $b$. Hence, random, block, or application-informed probes reduce this
risk.
\subsection{\textit{A priori} estimate for a slow band and a stiff cluster}
\label{sec:apriori-cluster}
The previous estimates are \textit{a posteriori}.  We now give an \textit{a
priori} estimate for a spectrum that consists of a slow band and a separated stiff cluster as follows
\begin{equation}
  h\spec(A)\subset E:=[-a,0]\cup[-c-r,\,-c+r],
  \qquad 0<a<c-r,\quad c>r>0 .
  \label{eq:two-band-set}
\end{equation}
\begin{theorem}
\label{thm:apriori-cluster}
Suppose that \eqref{eq:two-band-set} holds and $f(z)=e^{z}$.  For all integers
$k\ge p$, $m\ge0$ and every $\rho\in(a,c)$ there exists a polynomial
$P\in\mathcal A_{k+m,p}(f)$ such that
\begin{equation}
  \norm{P(hA)-f(hA) }_2\le\max_{z\in E}\abs{P(z)-e^{z}}
  \le\max\{\varepsilon_{\rm slow},\,\varepsilon_{\rm stiff}\},
  \label{eq:apriori-cluster-bound}
\end{equation}
where
\begin{equation*}
  \varepsilon_{\rm slow}=\frac{M\,(a/\rho)^{k+1}}{1-a/\rho},
  \qquad
  \varepsilon_{\rm stiff}=M\,(k+1)\Bigl(\frac{c+r}{\rho}\Bigr)^{k}
     \Bigl(\frac rc\Bigr)^{m}+e^{-(c-r)},
\end{equation*}
and $M=e^{\rho}(1-\rho/c)^{-m}$.
Consequently, for every unit vector $v$ and $s=k+m$,
\begin{equation}
  \min_{P\in\mathcal A_{s,p}(f)}\norm{P-f}_{L^2(\mu_{v,h})}
  \le\max\{\varepsilon_{\rm slow},\,\varepsilon_{\rm stiff}\}.
  \label{eq:apriori-measured-bound}
\end{equation}
\end{theorem}
%%%
\begin{proof}
Let $G(z)=(1+z/c)^{m}$ and $F(z)=e^{z}/G(z)$, which is analytic in the disc
$\abs z<c$.  On $\abs z=\rho$ we have $\abs{e^{z}}\le e^{\rho}$ and
$\abs{1+z/c}\ge1-\rho/c$, so $\abs F\le M$, and the Cauchy estimates for
$F(z)=\sum_{i\ge0}F_iz^{i}$ give $\abs{F_i}\le M\rho^{-i}$.  Let
$Q(z)=\sum_{i=0}^{k}F_iz^{i}$ and $P=QG$, a polynomial of degree $k+m$.  Since
$f-P=G\,(F-Q)$ and $F-Q=\mathcal O(z^{k+1})$, the derivatives of $P$ and $e^{z}$
at the origin agree up to order $k\ge p$, hence $P\in\mathcal A_{k+m,p}(f)$.

For $z\in[-a,0]$ we have $0<1+z/c\le1$, so $\abs{G(z)}\le1$ and
\[
  \abs{f(z)-P(z)}
  \le\abs{F(z)-Q(z)}
  \le\sum_{i>k}M\Bigl(\frac a\rho\Bigr)^{i}=\varepsilon_{\rm slow}.
\]
For $z\in[-c-r,-c+r]$ we have $\abs z\le c+r$ and $(c+r)/\rho>1$, so
$\abs{Q(z)}\le M(k+1)((c+r)/\rho)^{k}$.  Moreover $\abs{1+z/c}\le r/c$, so
$\abs{G(z)}\le(r/c)^{m}$, and $e^{z}\le e^{-(c-r)}$.  Therefore
$\abs{e^{z}-P(z)}\le\abs{Q(z)}\abs{G(z)}+e^{z}\le\varepsilon_{\rm stiff}$.  The
first inequality in \eqref{eq:apriori-cluster-bound} is the spectral theorem, and
\eqref{eq:apriori-measured-bound} follows because $\mu_{v,h}$ is a probability
measure supported in $E$.
 
\end{proof}
\begin{remark}\label{rmk:slow_band_stiff_cluster}
The quantities $\varepsilon_{\rm slow}$ and $\varepsilon_{\rm stiff}$ involve the
length $a$ of the slow band and the relative width $r/c$ of the cluster, but not
the length $h\Lambda$ of the interval.  For fixed $\rho$, balancing
$((c+r)/\rho)^{k}$ against $(r/c)^{m}$ requires
$m\approx k\log((c+r)/\rho)/\log(c/r)$, so the degree needed for a given accuracy
grows only logarithmically with the position of the cluster.  By contrast, RKC and ROCK 
enforce stability on the entire interval $I_h$ and needs $s\asymp\sqrt{h\Lambda/c_p}$ stages.  The same construction covers several
clusters, with one factor $(1+z/c_j)^{m_j}$ per cluster.  The theorem concerns
the undamped problem; the damped polynomial of Section~\ref{sec:adaptive-damping}
needs additional degree to compensate for the damping.  The bound is compared
with observed errors in Section~\ref{sec:partA}.
\end{remark}
\section{Interval damping}
\label{sec:adaptive-damping}
A polynomial can be highly accurate on the spectral measured support and still make a
large excursion in a spectral gap.  To limit such excursions we penalize the size
of the polynomial on the whole $I_h$ by introducing damping.
\subsection{Safety measure and damped projection}
\label{sec:leverage-aware-safety}
Let $\sigma_h$ denote the equilibrium arcsine measure of $I_h$,
\begin{equation}\label{eq:equil_measure}
  \dd\sigma_h(z)
  =\frac{\dd z}{\pi\sqrt{(z+h\Lambda)(-z)}}.
\end{equation}
Its orthonormal polynomials are the shifted Chebyshev polynomials
\begin{equation}
  \chi_0(z)=1,
  \qquad  \chi_k(z)=\sqrt2\,T_k\!\left(1+\frac{2z}{h\Lambda}\right),
  \quad k\ge1,
  \label{eq:shifted-cheby-basis}
\end{equation}
where $T_k$ is the Chebyshev polynomial of the first kind.  For $\eta\ge0$ we
define the order-preserving damped polynomial, with the safety penalty of
\cite{o2015class},
\begin{equation}
  R_{\eta}
  =\argmin_{P\in\mathcal A_{s,p}(f)}
   \left\{
     \norm{P-f}_{L^2(\mu_{m,h})}^2
     +\eta\norm{P}_{L^2(\sigma_h)}^2
   \right\}.
  \label{eq:adaptive-damped-poly}
\end{equation}
The measure $\mu_{m,h}$ determines the accuracy on the measured spectrum, and
$\sigma_h$ controls the size of the polynomial on the entire interval $I_h$.  

Problem \eqref{eq:adaptive-damped-poly} is solved in the basis $\chi_k$, which is
uniformly bounded on $I_h$, whereas the $\pi_k^{(h)}$ can be very large in
spectral gaps.  With $P=\sum_{k=0}^s a_k\chi_k$, $B_{jk}=\chi_k(z_j)$ and
$D_{\ell k}=\chi_k^{(\ell)}(0)$, $0\le\ell\le p$, the coefficient vector solves
the constrained ridge regression problem
\begin{equation}
  \min_{Da=d}
  \left\{
     \norm{W^{1/2}(Ba-\mathbf f)}_2^2+\eta\norm{a}_2^2
  \right\}.
  \label{eq:cheb-adaptive-ridge}
\end{equation}
It is solved by a null-space method: a QR factorization of $D^\top$ gives a
feasible vector and an orthonormal basis of the null space of $D$, and the
reduced augmented least-squares problem is solved by QR
\cite{trefethen1997numerical}.  This avoids squaring the condition number and
enforces the order constraints to working precision.
\subsection{Stability--accuracy analysis of the damped projection}
\label{sec:new-damping-results}
We first prove that the Gauss measured error and $L^2_{\sigma_h}$ norm of the damped projection are monotone with respect to the damping strength.
\begin{theorem}
\label{thm:monotone-tradeoff}
Let $R_{\eta}$ solve \eqref{eq:adaptive-damped-poly}, and define
$E(\eta)=\norm{R_\eta-f}_{L^2(\mu_{m,h})}^2$ and
$S(\eta)=\norm{R_\eta}_{L^2(\sigma_h)}^2$.  If $0\le\eta_1<\eta_2$, then
\begin{equation}
  E(\eta_1)\le E(\eta_2),
  \qquad
  S(\eta_2)\le S(\eta_1).
  \label{eq:monotone-tradeoff-result}
\end{equation}
Moreover, $E(\eta)\le E(0)+\eta S(0)$, where $R_0=R_{s,p}$ is the undamped
constrained projection.
\end{theorem}
\begin{proof}
We fix $\eta_1$ and compare $R_{\eta_1}$ with $R_{\eta_2}$. From the optimality of \eqref{eq:adaptive-damped-poly}, we have
\[
\|R_{\eta_1}-f\|_{L^2_{\mu_m,h}}^2
+\eta_1 \|R_{\eta_1}\|_{L^2_{\nu_{s,\gamma, M}}}^{2}\le \|R_{\eta_2}-f\|_{L^2_{\mu_m,h}}^2
+\eta_1 \|R_{\eta_2}\|_{L^2_{\nu_{s,\gamma, M}}}^{2}, 
\]
which means
$
E(\eta_1)+\eta_1 S(\eta_1)\le E(\eta_2)+\eta_1 S(\eta_2).
$
Similarly fix $\eta_2$, and we get
\begin{align*}
 E(\eta_1)+\eta_1S(\eta_1)
 &\le E(\eta_2)+\eta_1S(\eta_2),\\
 E(\eta_2)+\eta_2S(\eta_2)
 &\le E(\eta_1)+\eta_2S(\eta_1).
\end{align*}
Adding the two inequalities and rearranging terms yield
$(\eta_1-\eta_2) S(\eta_1)\le (\eta_1-\eta_2) S(\eta_2) $. Because $\eta_1-\eta_2<0$, so 
$S(\eta_2)\le S(\eta_1)$. Substituting this in
the first inequality yields $E(\eta_1)\le E(\eta_2)$.  Finally setting $\eta_1=\eta>0$ and $\eta_2=0$, we get 
$
E(\eta)\le E(\eta)+\eta S(\eta)\le E(0)+\eta S(0), 
$
this leads to $E(\eta)\le E(0)+\eta S(0)$.
 
\end{proof}
We prove in the next theorem that the adaptive damping improves the global boundness in $L^{\infty}$ norm on $I_h$.
\begin{theorem}
\label{thm:order-preserve-uniform-bound}
For $\eta>0$ the solution $R_\eta$ of \eqref{eq:adaptive-damped-poly} satisfies
\begin{equation}
  \norm{R_\eta}_{L^\infty(I_h)}
  \le
  \sqrt{2s+1}\, \inf_{Q\in\mathcal A_{s,p}(f)}
  \left(
    \frac{\norm{Q-f}_{L^2(\mu_{m,h})}^2}{\eta}
    +\norm{Q}_{L^2(\sigma_h)}^2
  \right)^{1/2}.
  \label{eq:adaptive-uniform-bound}
\end{equation}
\end{theorem}
\begin{proof}
For every $Q\in\mathcal A_{s,p}(f)$, optimality of $R_\eta$ in \eqref{eq:adaptive-damped-poly} gives
\[
  \eta\norm{R_\eta}_{L^2(\sigma_h)}^2
  \le\norm{Q-f}_{L^2(\mu_{m,h})}^2+\eta\norm{Q}_{L^2(\sigma_h)}^2 .
\]
By \eqref{eq:shifted-cheby-basis}, the reproducing kernel of $\Pm_s$ in
$L^2(\sigma_h)$ satisfies \cite{verwer1990convergence}
\[  \sum_{k=0}^s\chi_k(z)^2=1+2\sum_{k=1}^sT_k\Bigl(1+\frac{2z}{h\Lambda}\Bigr)^2
  \le2s+1,\qquad z\in I_h.
\]
Also, the variational characteristic property of the reproducing kernel of $\mathcal{P}_s$ in $L^2(\sigma_h)$ gives that
\[ \abs{R_\eta(z)}^2\le(2s+1)\norm{R_\eta}_{L^2(\sigma_h)}^2.
\]
So, combining the
two inequalities gives \eqref{eq:adaptive-uniform-bound}.
 
\end{proof}
\section{Practical implementation}
\label{sec:prac-adaptive-damping}
Theorem~\ref{thm:order-preserve-uniform-bound} guarantees that the damped
polynomial is uniformly bounded on $I_h$ while the order conditions are kept,
but it does not ensure contractivity for the stability of numerical integrators.  Contractivity is therefore verified
\textit{a posteriori} for the computed polynomial.  The construction of the damped CD
polynomial is summarized in Algorithm~\ref{alg:adaptive-polynomial}, and the
complete time-stepping scheme is summarized in Algorithm~\ref{alg:cd-time-stepping}.
\subsection{Fit and stability indicators}
\label{sec:adaptive-alg-app}
For given $h$, degree $s$ and order $p$, let $R_\eta$ be the minimizer of
\eqref{eq:adaptive-damped-poly}, and denote the fit and stability indicators by
\begin{equation}
  \varepsilon_\eta
  :=\norm{R_\eta-f}_{L^2(\mu_{m,h})},
  \qquad
  \rho_\eta
  :=\max_{z\in I_h}\abs{R_\eta(z)}.
  \label{eq:fit-and-stability}
\end{equation}
For $f(z)=e^z$ the order constraints include $R_\eta(0)=1$, so $\rho_\eta\ge1$,
and the practical contractivity test is
\begin{equation}
  \rho_\eta\le1+\delta_{\rm stab},
  \label{eq:practical-contractivity-test}
\end{equation}
with a small prescribed parameter $\delta_{\rm stab}$.  For symmetric $A\preceq0$ this
implies $\norm{R_\eta(hA)}_2\le1+\delta_{\rm stab}$, so each step of the
homogeneous linear problem satisfies
$\norm{y_{n+1}}_2\le(1+\delta_{\rm stab})\norm{y_n}_2$.  For a polynomial that
approximates a $\phi_j$-function directly, a bound on $I_h$ is not a sufficient
stability condition; Section~\ref{sec:induced-phi} gives a construction for
semilinear problems that avoids this issue.

To compute $\rho_\eta$ we set $r_\eta(x)=R_\eta(h\Lambda(x-1)/2)$,
$-1\le x\le1$.  Since $r_\eta$ is a real polynomial, we can compute $\rho_\eta$ by stationary points of $r_\eta(x)$ and two ending points.
\begin{equation}
  \rho_\eta
  =\max_{x\in\mathcal X_\eta}\abs{r_\eta(x)},
  \qquad
  \mathcal X_\eta
  =\{-1,1\}\cup
    \{x\in(-1,1):r_\eta'(x)=0\}.
 \label{eq:stationary-point-maximum}
\end{equation}
The stationary points are computed in the Chebyshev basis, and $r_\eta$ is
evaluated by the Clenshaw recurrence \cite{Clenshaw1955}; for large degree the
computed roots are checked against a fine grid.
\subsection{Determining the degree and the damping parameter}
\label{sec:degree-and-damping}
 The degree is selected before the damping.  Let $\tau_{\rm pre}$ and $\tau_{\rm fit}$ with $\tau_{\rm pre}<\tau_{\rm fit}$ be two given tolerances where
\[
\begin{aligned}
\tau_{\rm pre}:& \text{ pre-damping tolerance for the constrained CD projection \eqref{eq:exact-tail-order-decomposition}},\\
\tau_{\rm fit}:& \text{ post-damping tolerance for the Ridge regression \eqref{eq:cheb-adaptive-ridge}}.
\end{aligned}
\]
Also,  let $\Delta_s$ denote the measured error, i.e., the square root of the right-hand side of \eqref{eq:exact-tail-order-decomposition}, at a given degree $s$. 
A polynomial in $\mathcal A_{s,p}(f)$
can be contractive on $I_h$ only if (see, e.g.,
\cite{AbdulleMedovikov2001,HairerWanner1996})
\begin{equation}
  s\ \ge\ s_{\min}(h\Lambda,p):=\max\Bigl\{p,\ \bigl\lceil\sqrt{h\Lambda/c_p^{*}}\,\bigr\rceil\Bigr\},
  \label{eq:minimum-stable-degree}
\end{equation}
where $c_p^{*}$ is the constant of the optimal stability polynomial of order $p$,
with $c_1^{*}=2$ and $c_2^{*}\approx0.82$.  For clustered spectra the measured
error may already be small for $s<s_{\min}$, so the search starts at $s_{\min}$,
and the degrees beyond $s_{\min}$ are spent on accuracy.  We choose the smallest
$s$ with $s_{\min}\le s<m$ for which $\Delta_s\le\tau_{\rm pre}$.  The strict
inequality between the tolerances reserves part of the error budget for the
accuracy lost due to the damping.  If no such $s$ exists, the probe length $m$ needs to be extended. This is because at $s=m-1$ the observed coefficient tail in
\eqref{eq:exact-tail-order-decomposition} is empty.

Theorem~\ref{thm:monotone-tradeoff} implies $\varepsilon_\eta$ nondecreasing in $\eta$, but $\rho_\eta$ need not be monotone as it is $L^\infty(I_h)$ norm. So in practice, we choose $\eta_{\min}>0$, $r>1$ and define an increasing candidate set of $\eta$ by
$
  \mathcal G_\eta
  =\{0\}\cup\{\eta_{\min}r^j:0\le j\le J\},
$
and test each $\eta$ in increasing order.  If the following accepted candidates set
\begin{equation} \label{eq:selected-damping}
  \mathcal G_\eta^{\rm acc}
  =\left\{\eta\in\mathcal G_\eta:
      \varepsilon_\eta\le\tau_{\rm fit},\quad
      \rho_\eta\le1+\delta_{\rm stab}\right\}
 \end{equation}
is nonempty, then we set 
$
  \eta_*=\min\mathcal G_\eta^{\rm acc}.
$   By \eqref{eq:monotone-tradeoff-result} it has the smallest fit error among the accepted candidates.%, and once $\varepsilon_\eta>\tau_{\rm fit}$ the search can stop for the current degree.
If no candidate is accepted for any degree, we decrease $h$ or improve the probe vector $v$.
%%%
\begin{algorithm}[t]
\caption{Construction of an order-constrained, damped, contractive polynomial}
\label{alg:adaptive-polynomial}
\begin{algorithmic}[1]
\Require probe data $(\alpha,\beta,\theta,w)$ of attained length $m$;
         step $h$; verified bound $\Lambda$; order $p$;
         tolerances $\tau_{\rm pre}<\tau_{\rm fit}$ and $\delta_{\rm stab}$;
         increasing damping grid $\mathcal G_\eta$
\Ensure accepted $(s,\eta_*,a_*,\varepsilon_*,\rho_*)$, or a failure flag
\State $z_j\gets h\theta_j$, $f_j\gets e^{z_j}$,
       $W\gets\operatorname{diag}(w_1,\ldots,w_m)$
\State Evaluate $p_k(\theta_j)=\pi_k^{(h)}(z_j)$, $0\le k\le m-1$, by
       \eqref{eq:stieltjes-recurr} and set
       $\widehat c_k\gets\sum_{j=1}^m w_jf_jp_k(\theta_j)$
\For{$s=s_{\min},\ldots,m-1$, with $s_{\min}$ from \eqref{eq:minimum-stable-degree}}
  \State Compute the indicator $\Delta_s$ from
         Theorem~\ref{thm:constrained-tail-decomp}
  \If{$\Delta_s>\tau_{\rm pre}$}
     \State \textbf{continue}
  \EndIf
  \State Form $B_{jk}=\chi_k(z_j)$ and
         $D_{\ell k}=\chi_k^{(\ell)}(0)$,
         $0\le\ell\le p$, $0\le k\le s$
  \For{$\eta\in\mathcal G_\eta$ in increasing order}
     \State Solve \eqref{eq:cheb-adaptive-ridge} by the null-space QR method for
            $a_\eta$; $\varepsilon_\eta\gets\norm{W^{1/2}(Ba_\eta-\mathbf f)}_2$
     \If{$\varepsilon_\eta>\tau_{\rm fit}$}
        \State \textbf{break}
        \Comment{Theorem~\ref{thm:monotone-tradeoff}}
     \EndIf
     \State Compute $\rho_\eta$ from \eqref{eq:stationary-point-maximum}
     \If{$\rho_\eta\le1+\delta_{\rm stab}$}
        \State \Return $(s,\eta,a_\eta,\varepsilon_\eta,\rho_\eta)$
     \EndIf
  \EndFor
\EndFor
\State \Return failure
\end{algorithmic}
\end{algorithm}
%%%
\subsection{Computation of the polynomial projection}
\label{sec:application}
\paragraph{Computation in the Lanczos probing basis.} The undamped projection $R_{s,p}$ is computed in the Lanczos basis.  
If an order constrained CD projection is stored as
  $R(z)=\sum_{k=0}^sc_k\pi_k^{(h)}(z)$, 
then for $s\le m-1$ and $\beta_k>0$, $0\le k<s$, we define the following recurrence
\begin{equation*}
  g_{-1}=0,
  \qquad g_0=b,
  \qquad
  g_{k+1}
  =\frac{(A-\alpha_kI)g_k-\beta_{k-1}g_{k-1}}{\beta_k}.
 \end{equation*}
From \eqref{eq:scaled-recurr}, it gives
$g_k=p_k(A)b=\pi_k^{(h)}(hA)b$, so
  $R(hA)b=\sum_{k=0}^sc_kg_k$.  
Note that $\alpha_k, \beta_k$ are independent of $h$; only $c_k$ in \eqref{eq:constrained-coeff-formula} change with respect to $h$ and the target function $f(z)$. This recurrence can efficiently compute $R_{s,p}$.  
\paragraph{Computation in the normalized Chebyshev basis.} 
The accepted damped polynomial $R_{\eta_*}$ is computed in the Chebyshev basis. The damped solver \eqref{eq:adaptive-damped-poly} returns the projection 
$  R(z)=a_0+\sqrt2\sum_{k=1}^sa_k
  T_k\!\left(1+\frac{2z}{h\Lambda}\right).
$
We define a shifted matrix 
 $ \widehat A=I+\frac{2}{\Lambda}A,
  \;\operatorname{spec}(\widehat A)\subset[-1,1]$,
 and let $\widetilde a_0=a_0$ and
$\widetilde a_k=\sqrt2a_k$ for $k\ge1$.  Recall that the matrix Clenshaw recurrence is $ d_{s+1}=d_{s+2}=0$,
\begin{equation}\label{eq:matrix-clenshaw-final}
\begin{aligned}
  d_k&=2\widehat A d_{k+1}-d_{k+2}+\widetilde a_k b,
       \qquad k=s,s-1,\ldots,1,\\ %\label{eq:matrix-clenshaw-recurrence}\\
  R(hA)b&=\widehat A d_1-d_2+\widetilde a_0b.
\end{aligned}
\end{equation}
When $k=s$ the product is skipped as $d_{s+1}=0$,
so the total cost is exactly $s$ products with $A$.   
%%%
\paragraph{Control and monitor amplification.}
Finally, the condition
$\rho_{\eta_*}\le1+\delta_{\rm stab}$ only controls the final result
$R_{\eta_*}(hA)$, but it does not control the bounds of intermediate vectors $g_k$ or $d_k$ \cite{verwer1990convergence}. For the practical recurrence, we therefore monitor the internal amplification factor 
\begin{equation}
  \mathcal M_{\rm int}(b)
  =\frac{1}{\norm b_2}
   \max_k\norm{u_k}_2,
  \label{eq:internal-amp}
\end{equation}
where $u_k=g_k$ for the probe-basis recurrence and $u_k=d_k$ for Chebyshev basis. Large values of $\mathcal M_{\rm int}$ indicate possible round-off amplification even when the final polynomial is contractive. 
\subsection{Time stepping and global error}
\label{sec:time-stepping-global-error}
The results of Sections~\ref{sec:measure-adapted-polynomial}
and~\ref{sec:adaptive-damping} concern a single action $R(hA)b$.  For a linear problem $y'=Ay$ the integrator applies the same polynomial at every
step,
\begin{equation}
  y_{n+1}=R(hA)\,y_n,\qquad n=0,1,\ldots,N-1,
  \label{eq:cd-time-stepping}
\end{equation}
and the probe is computed once from the initial state $y_0$.  Because all functions of
$A$ commute, the error of the whole trajectory is controlled by the one-step
error in the spectral measure of $y_0$.
\begin{proposition}
\label{prop:global-error}
Let $A=A^\top\preceq0$ with $\spec(A)\subset[-\Lambda,0]$, let $y_0\ne0$ and
$v=y_0/\norm{y_0}_2$, and let $R$ be any polynomial with
$\rho=\max_{z\in I_h}\abs{R(z)}$.  Then the iterates \eqref{eq:cd-time-stepping}
satisfy, for every $n\ge1$,
\begin{equation}
  \norm{y_n-\e^{nhA}y_0}_2
  \le\Bigl(\sum_{k=0}^{n-1}\rho^{k}\Bigr)\,
     \norm{\e^{z}-R}_{L^2(\mu_{v,h})}\,\norm{y_0}_2 .
  \label{eq:global-error}
\end{equation}
The bound is relative to $\norm{y_0}_2$ and not to the norm of the evolved solution. In particular, if $\rho\le1+\delta_{\rm stab}$, the first factor is at most
$n\,\e^{(n-1)\delta_{\rm stab}}$.
\end{proposition}
%%%
\begin{proof}
Write $E=\e^{hA}$ and $R=R(hA)$.  Since $E$ and $R$ commute,
$E^n-R^n=\sum_{k=0}^{n-1}E^{\,n-1-k}R^{k}(E-R)$.  The spectral theorem gives
$\norm{E^{j}}_2\le1$ and $\norm{R^{k}}_2\le\rho^{k}$. Also,
\eqref{eq:exact-vector-error-measure} with $b=v=y_0/\norm{y_0}_2$ gives
$\norm{(E-R)y_0}_2=\norm{\e^z-R}_{L^2(\mu_{v,h})}\norm{y_0}_2$.  Applying the
identity to $y_0$ and taking norms proves \eqref{eq:global-error}.  The second
statement follows from $\sum_{k<n}(1+\delta_{\rm stab})^{k}\le
n\,\e^{(n-1)\delta_{\rm stab}}$.
 
\end{proof}
\begin{remark}\label{remark:parameters_decision}
The normalized initial state is the natural probe for a whole trajectory, and no
transfer factor $\Gamma(b|v)$  of Theorem~\ref{thm:probe-transfer} appears; for a different initial vector $b$  
$\Gamma(b\mid v)$ enters.  By
Theorem~\ref{thm:gauss-spectral-transfer},
$\norm{\e^z-R_{\eta_*}}_{L^2(\mu_{v,h})}$ equals the computed indicator
$\varepsilon_{\eta_*}$ defined in \eqref{eq:fit-and-stability} up to the quadrature term, so \eqref{eq:global-error}
links the fit tolerance to a final-time tolerance.  For $N=T/h$ steps and a
target accuracy ${\rm tol}$ relative to $\norm{y_0}_2$ we take
\begin{equation}
  \tau_{\rm fit}\approx{\rm tol}/N,\qquad \delta_{\rm stab}\lesssim1/N .
  \label{eq:tol-rule}
\end{equation}
\end{remark}
\begin{algorithm}[t]
\caption{Christoffel--Darboux stabilized integration of $y'=Ay$, $y(0)=y_0$}
\label{alg:cd-time-stepping}
\begin{algorithmic}[1]
\Require product $x\mapsto Ax$; initial state $y_0$; final time $T$; step $h$
         with $N=T/h$; bound $\Lambda$; order $p$; target accuracy ${\rm tol}$;
         probe length $m_p$
\Ensure approximation $y_N\approx\e^{TA}y_0$
\State $v\gets y_0/\norm{y_0}_2$; run the Lanczos recurrence
       \eqref{eq:lanczos-recurr} and compute $(\alpha,\beta,\theta,w)$ and $m$
       \Comment{$m$ products, once}
\State $\tau_{\rm fit}\gets{\rm tol}/N$; choose $\tau_{\rm pre}<\tau_{\rm fit}$
       and $\delta_{\rm stab}\lesssim1/N$
       \Comment{rule \eqref{eq:tol-rule}}
\State Run Algorithm~\ref{alg:adaptive-polynomial} to obtain $(s,\eta_*,a_*)$
       \Comment{scalar work only}
\If{failure}
   \State increase $m_p$ and extend the probe, or reduce $h$; go to line 2
\EndIf
\For{$n=0,\ldots,N-1$}
   \State $y_{n+1}\gets R_{\eta_*}(hA)\,y_n$ by the recurrence
          \eqref{eq:matrix-clenshaw-final}; monitor $\mathcal M_{\rm int}(y_n)$
          \Comment{$s$ products}
\EndFor
\State If the step size is changed, repeat lines 2--3 only: by
       \eqref{eq:scaled-recurr} the probe is reused
\end{algorithmic}
\end{algorithm}
\subsection{Integrators for semilinear problems}
\label{sec:induced-phi}
For a semilinear problem $y'=Ay+g(y)$, exponential integrators require
$\phi_j(hA)$ in addition to $e^{hA}$ \cite{HochbruckOstermann2010}.  Instead of
fitting each $\phi_j$ separately, we derive the approximations from the accepted
propagator.  Let $R\in\mathcal A_{s,p}(e^{z})$ with $p\ge2$.  Because
$R(0)=R'(0)=1$, the functions below are polynomials:
\begin{equation}
  P_1(z)=\frac{R(z)-1}{z},
  \qquad
  P_2(z)=\frac{P_1(z)-1}{z}.
  \label{eq:induced-phi}
\end{equation}
%%%
\begin{proposition}
\label{prop:induced-phi}
The polynomials $P_1$ and $P_2$ have degree $s-1$ and $s-2$, they satisfy
$P_j^{(\ell)}(0)=\phi_j^{(\ell)}(0)$ for $0\le\ell\le p-j$, and
\begin{equation}
  P_j(z)-\phi_j(z)=\frac{R(z)-e^{z}}{z^{j}},\qquad j=1,2 .
  \label{eq:induced-phi-error}
\end{equation}
In particular, for every vector $b$,
$h^{j}\bigl(P_j(hA)-\phi_j(hA)\bigr)A^{j}b=\bigl(R(hA)-e^{hA}\bigr)b$.
\end{proposition}
\begin{proof}
The identities \eqref{eq:induced-phi-error} follow from
$\phi_1(z)=(e^{z}-1)/z$ and $\phi_2(z)=(\phi_1(z)-1)/z$, and the derivative
conditions from $R(z)-e^{z}=\mathcal O(z^{p+1})$.
 
\end{proof}
We use \eqref{eq:induced-phi} in the second-order exponential Runge--Kutta scheme
\begin{equation}
\begin{aligned}
  a_n&=y_n+hP_1(hA)\bigl(Ay_n+g(y_n)\bigr),\\
  y_{n+1}&=a_n+hP_2(hA)\bigl(g(a_n)-g(y_n)\bigr),
\end{aligned}
\label{eq:etd2-poly}
\end{equation}
which with $\phi_1,\phi_2$ in place of $P_1,P_2$ is the classical two-stage method
reviewed in \cite{HochbruckOstermann2010}.  Because $y+hP_1(hA)Ay=R(hA)y$, the
scheme reduces to $y_{n+1}=R(hA)y_n$ for $g\equiv0$.  Its linear stability
function is thus exactly the contractive polynomial $R$, and no separate
stability condition for the $\phi$-approximations arises.  A Taylor expansion
with $P_1(0)=1$, $P_1'(0)=\tfrac12$ and $P_2(0)=\tfrac12$ shows that
\eqref{eq:etd2-poly} has classical order two.  The Chebyshev coefficients of
$P_1$ and $P_2$ are obtained from those of $R$ by two divisions by the linear
factor $z$, and both polynomials are applied by the recurrence
\eqref{eq:matrix-clenshaw-final}.  One step costs $2s-2$ products with $A$, and
the probe is reused for all actions of all steps.
%%%
\section{Numerical experiments}
\label{sec:numerical-experiments}
Section~\ref{sec:partA} studies the approximation of $e^{hA}$ for matrices with
prescribed spectra, Section~\ref{sec:partB} applies
Algorithm~\ref{alg:cd-time-stepping} to 2D linear diffusion
problems, and Section~\ref{sec:partC} tests the induced $\phi$-polynomials on a
semilinear problem.  
\subsection{Methods, measures of error, and parameters}
\label{sec:numerical-setup}
We compare the following methods.
\begin{itemize}
\item \textbf{CD.} The order-constrained damped polynomial $R_{\eta_*}$ of
  \eqref{eq:adaptive-damped-poly}, fitted on the Lanczos--Gauss measure
  $\mu_{m,h}$, with $\eta_*$ selected by \eqref{eq:selected-damping}.
\item \textbf{Interval projection.} The same problem
  \eqref{eq:adaptive-damped-poly} with $\mu_{m,h}$ replaced by the arcsine
  measure $\sigma_h$ of \eqref{eq:equil_measure}.  It uses no probe and is a
  constrained Chebyshev expansion of $e^{z}$ on $I_h$
  \cite{TalEzerKosloff1984}.  It differs from CD only in the measure and thus
  isolates the effect of the probe.
\item \textbf{RKC2.} The second-order Runge--Kutta--Chebyshev method with the
  standard damping $\epsilon=2/13$
  \cite{SommeijerShampineVerwer1998,VerwerSommeijerHundsdorfer2004}, in stage
  form.  The stage number is the smallest $s$ whose real stability boundary
  $\beta(s)\approx0.653\,s^2$ contains $h\Lambda$.
\item \textbf{ROCK2.} The second-order method of \cite{AbdulleMedovikov2001}, in
  stage form with the tabulated coefficients and the stage-selection rule of the
  \texttt{rock2} code \cite{OrdinaryDiffEq_StabilizedRK}, with at most $200$
  stages.
\end{itemize}
%%%
\paragraph{Accuracy and work.}
For a unit vector $b$ and a polynomial $P$ the action error is
\begin{equation}
  \mathcal E_{\rm act}(P;b)
  :=\norm{(P(hA)-e^{hA})b}_2
  =\norm{P-e^{z}}_{L^2(\mu_{b,h})} .
  \label{eq:approx-error}
\end{equation}
For time integration we report $\norm{y_N-y(T)}_2/\norm{y_0}_2$, consistent with \eqref{eq:global-error}.  Work is the number of products with $A$; for CD it
includes the $m$ products of the probe unless stated otherwise.  None of the four
methods needs inner products during the time stepping.  

Reference solutions of the linear problems are computed via $Qe^{T\Lambda_A} Q^{\top}y_0$ with an eigendecomposition of $A=Q\Lambda_A Q^\top$.  The reference solution of the semilinear problem in
is computed with an implicit Radau method \cite{scipy_radau_doc} at tolerance
$10^{-12}$; to separate the error of the polynomial approximation from the
time-discretization error, we also run the scheme \eqref{eq:etd2-poly} with the
exact $\phi_1(hA)$ and $\phi_2(hA)$ at the same step size.

\paragraph{Parameters.}
Table~\ref{tab:parameters} lists the parameters.  All computations use IEEE double precision and fixed random seed = 20261113, and every accepted
CD polynomial satisfies $\rho_{\eta_*}\le 1+2\times10^{-14}$. 
\begin{table}[t]
\centering
\caption{Parameters used in all experiments.}
\label{tab:parameters}
\small
\begin{tabular}{@{}ll@{}}
\toprule
Quantity & Value \\
\midrule
consistency order & $p=2$ \\
spectral bound $\Lambda$ &  $\max\abs{\lambda}$ for diagonal matrices \\
{} & Gershgorin bound for discretized operators \\
Lanczos probe & full reorthogonalization, applied twice; $\tau_{\rm br}=10^{-12}$ \\
contractivity test & $\delta_{\rm stab}=10^{-8}$; $\rho_\eta$ from stationary points \\
{} & and $40(s+1)+1$ grid points \\
damping grid $\mathcal G_\eta$ & $\{0\}\cup\{10^{-24+j/4}:0\le j\le112\}$ in Section~\ref{sec:partA} \\
 & $\{0\}\cup\{10^{-16+j/2}:0\le j\le40\}$ in Sections~\ref{sec:partB} and~\ref{sec:partC} \\
tolerances & $\tau_{\rm fit}={\rm tol}/N$, $\tau_{\rm pre}=\tau_{\rm fit}/10$ \\
minimum degree & $s_{\min}$ from \eqref{eq:minimum-stable-degree} with $c_2^{*}=0.82$ \\
interval projection & measure $\sigma_h$ discretized by \\
{}& $\max\{400,\,8(s+1)\}$ Gauss--Chebyshev nodes \\
\bottomrule
\end{tabular}
\end{table}
\subsection{Approximation of the exponential for different spectra}
\label{sec:partA}
The matrix $A$ is diagonal of size $400$, with  four spectra considered in Table~\ref{tab:partA-equal-work}.  The probe $v$ is a normalized Gaussian random vector with unit $L^2$ norm, except in S4 where $v$'s entries are multiplied by $e^{\lambda_i/40}$ before normalization; $v$ serves both as the probe and as the vector to which the polynomial is applied. We take $h=0.05$, so $h\Lambda=50$ and $s_{\min}=8$, and a probe of length $m=48$.

\begin{figure}[t!]
  \centering
  \includegraphics[width=0.92\linewidth]{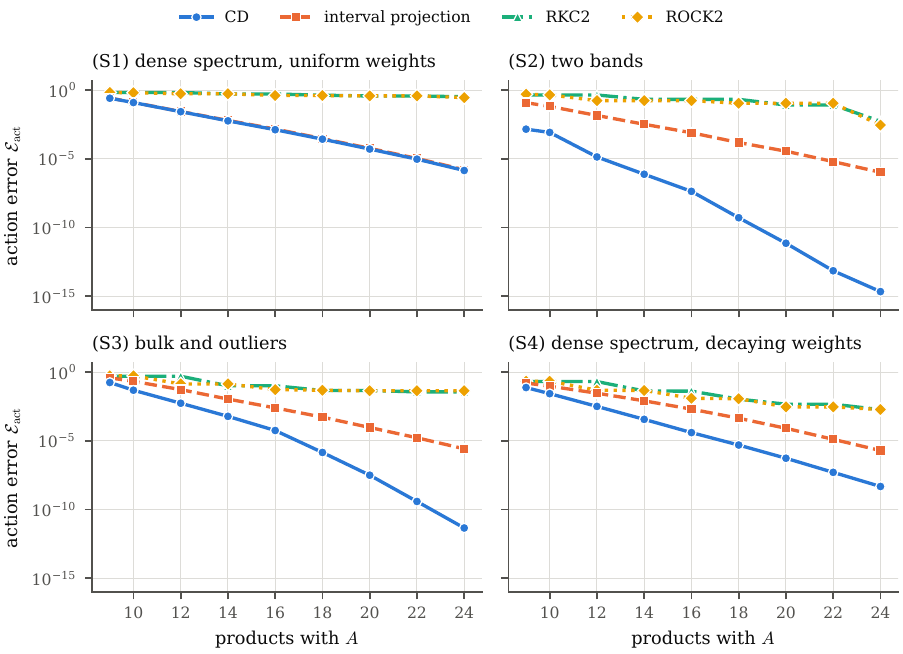}
  \caption{Action error \eqref{eq:approx-error} against the number of
  products with $A$ for the four spectra of Table~\ref{tab:partA-equal-work}.
  CD and the interval projection use one polynomial of the given degree; RKC2 and
  ROCK2 use the best combination of substeps and stages within the same budget.}
  \label{fig:partA-spectra}
\end{figure}

CD and the interval projection are compared at equal degree $s$, that is, at $s$
products per action.  A classical stabilized method would not use one step with
more stages than stability requires. So for RKC2 and ROCK2, we report for each
budget of $s$ products, the smallest error over all admissible combinations of
$k$ substeps of length $h/k$ with at most $\lfloor s/k\rfloor$ stages.  The
results are shown in Figure~\ref{fig:partA-spectra} and
Table~\ref{tab:partA-equal-work}.
%%%
\begin{table}[t!]
\centering
\caption{Model spectra (number of eigenvalues in $(\cdot)$) and action error
at equal work.}
\label{tab:partA-equal-work}
\small
\begin{tabular}{@{}lrcccc@{}}
\toprule
 & products & CD & interval & RKC2 & ROCK2 \\
\midrule
\multicolumn{6}{@{}l}{S1: dense spectrum, uniform weights; $[-1000,-0.02]$ (400)}\\
 & 16 & $1.3\times10^{-3}$ & $1.5\times10^{-3}$ & $5.2\times10^{-1}$ & $4.0\times10^{-1}$ \\
 & 24 & $1.4\times10^{-6}$ & $1.6\times10^{-6}$ & $3.3\times10^{-1}$ & $2.8\times10^{-1}$ \\
\addlinespace
\multicolumn{6}{@{}l}{S2: two bands; $[-10,-0.02]$ (120) $\cup$ $[-1000,-900]$ (280)}\\
 & 16 & $4.3\times10^{-8}$ & $7.9\times10^{-4}$ & $2.1\times10^{-1}$ & $1.7\times10^{-1}$ \\
 & 24 & $2.2\times10^{-15}$ & $1.0\times10^{-6}$ & $5.3\times10^{-3}$ & $2.9\times10^{-3}$ \\
\addlinespace
\multicolumn{6}{@{}l}{S3: bulk and outliers; $[-100,-0.02]$ (390) $\cup$ $[-1000,-550]$ (10)}\\
 & 16 & $5.6\times10^{-5}$ & $2.5\times10^{-3}$ & $1.0\times10^{-1}$ & $5.3\times10^{-2}$ \\
 & 24 & $4.6\times10^{-12}$ & $2.6\times10^{-6}$ & $3.6\times10^{-2}$ & $4.4\times10^{-2}$ \\
\addlinespace
\multicolumn{6}{@{}l}{S4: spectrum of S1, decaying weights $v_i\propto g_i\,e^{\lambda_i/40}$}\\
 & 16 & $4.0\times10^{-5}$ & $2.0\times10^{-3}$ & $4.1\times10^{-2}$ & $1.2\times10^{-2}$ \\
 & 24 & $4.8\times10^{-9}$ & $2.0\times10^{-6}$ & $1.8\times10^{-3}$ & $1.9\times10^{-3}$ \\
\bottomrule
\end{tabular}
\end{table}
\begin{enumerate}
\item[(a)] \emph{No structure (S1).}  When the eigenvalues and the weights are
dense in the interval, the CD and interval projections nearly coincide.  The CD
error is between $2\%$ and $12\%$ smaller than the interval error; the probe
brings no gain.
\item[(b)] \emph{Gaps and outliers (S2, S3).}  The CD error decreases much faster
with the degree.  It is smaller than the interval projection error by factors of
$1.8\times10^{4}$ (S2) and $44$ (S3) at $16$ products, and by $4.8\times10^{8}$
(S2) and $5.7\times10^{5}$ (S3) at $24$ products.
\item[(c)] \emph{Decaying weights (S4).}  The spectrum is the same as S1, but the
weights differ.  The CD error is smaller than the interval error by a factor of
$50$ at $16$ products and $400$ at $24$.  A spectral gap is thus not necessary
for a gain; strongly nonuniform weights are sufficient.
\item[(d)] \emph{RKC2 and ROCK2.}  The two classical methods behave alike.  Their
errors lie between $2\times10^{-3}$ and $0.7$ for all budgets, and between $16$
and $24$ products the smaller of the two exceeds the CD error by factors from
$300$ (S1, S4) to more than $10^{12}$ (S2).  Their stability polynomials are
bounded by a constant close to one on $I_h$, so components with
$\abs{h\lambda}\gg1$ are barely reduced in one step, whereas $e^{h\lambda}$ is
negligible there.
\end{enumerate}
A vector with substantial mass in stiff modes, as in S1--S3, is the least
favorable case for RKC2 and ROCK2; smooth data, for which this effect is weaker,
are included in Section~\ref{sec:partB}.

The spectrum S2 is of the form \eqref{eq:two-band-set} with
$(a,c,r)=(0.5,\,47.5,\,2.5)$.  The \textit{a priori} error bound
\eqref{eq:apriori-cluster-bound}, minimized over $k$, $m$ and $\rho$, is
$5.1\times10^{-4}$ at $s=16$ and $3.8\times10^{-7}$ at $s=24$.  The observed CD
errors, $4.3\times10^{-8}$ and $2.2\times10^{-15}$, are several orders of
magnitude smaller, so the bound is not sharp.

In addition, damping is necessary. For S2 at degree $16$ the undamped projection $R_{s,p}$
reaches $57$ inside the spectral gap, whereas the accepted damped polynomial is
bounded by one on $I_h$.  The internal amplification \eqref{eq:internal-amp} of
the Clenshaw recurrence is at most $2.7$ for all four spectra.

\subsection{Linear diffusion problems}
\label{sec:partB}
\begin{figure}[t!]
  \centering
  \includegraphics[width=0.92\linewidth]{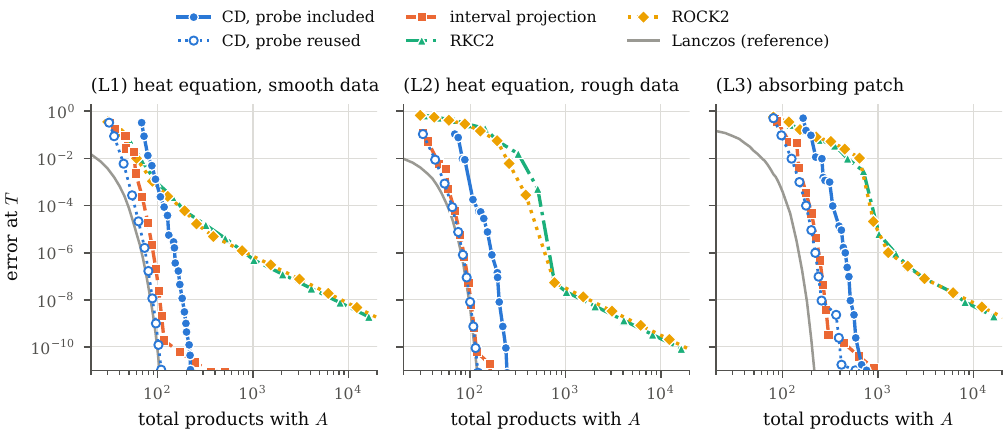}
  \caption{Linear problems: error at $T=0.02$ against the total number of
  products with $A$.  For CD, filled markers include the probe and open markers
  exclude it.  The grey line is the Lanczos approximation of
  Remark~\ref{cor:full-degree-krylov}, which requires inner products and the basis
  storage.}
  \label{fig:partB-work}
\end{figure}

We consider \eqref{eq:pde-model} with $g\equiv s\equiv 0$ on $\Omega = [0, 1]^2$ with
$u\equiv 0$ on $\partial \Omega$, discretized by the five-point finite-difference
scheme on $64\times64$ interior points, and   $T=0.02$.
\begin{description}
\item[L1] Heat equation with $D=1$, $\kappa=0$ and the smooth initial state
  $u_0=C\exp(-((x-0.4)^2+(y-0.45)^2)/0.15^2)$; here $\Lambda=3.38\times10^{4}$.
\item[L2] The same operator with a Gaussian random initial vector, that is,
  rough initial data.
\item[L3] Absorbing patch with $D=1$ and $\kappa=2\times10^{5}$ on
  $[0.45,0.75]^2$, $\kappa=0$ elsewhere, with the initial state of L1, which
  overlaps the patch.  In absolute value, the spectrum consists of a slow
  diffusion band $[44,\,3.38\times10^{4}]$ and a cluster of $361$ stiff
  eigenvalues in $[2.00\times10^{5},\,2.34\times10^{5}]$ that carries $11\%$ of
  the squared norm of the initial state.
\end{description}
The initial states are normalized.  For $N$ equal steps, CD is run as
Algorithm~\ref{alg:cd-time-stepping} with the probe computed from $u_0$; the
probe length starts at $s_{\min}+8$ and is extended until
Algorithm~\ref{alg:adaptive-polynomial} returns a polynomial.  The interval
projection is selected by the same algorithm with $\sigma_h$ in place of the
Gauss measure.  Both are run for $N=2^{j}$ steps, $0\le j\le 6$, and
${\rm tol}\in\{10,1,\ldots,10^{-10}\}$, and for each accuracy the cheapest run
is reported.  RKC2 and ROCK2 use their minimal stage numbers and $N=2^{j}$
steps, $0\le j\le13$.  The results are shown in Figure~\ref{fig:partB-work} and
Table~\ref{tab:partB-cost}.
%%%

\begin{table}[t!]
\centering
\caption{Linear problems: smallest number of products with $A$ with which each
method reaches the given error at $T$.  ``CD, reused'' excludes the probe.}
\label{tab:partB-cost}
\small
\begin{tabular}{@{}llrrrrr@{}}
\toprule
 & error & CD & CD, reused & interval & RKC2 & ROCK2 \\
\midrule
L1 & $10^{-2}$ & 87 & 44 & 59 & 68 & 88 \\
 & $10^{-4}$ & 117 & 63 & 79 & 192 & 192 \\
 & $10^{-6}$ & 153 & 80 & 96 & 1024 & 1536 \\
 & $10^{-8}$ & 191 & 96 & 110 & 8192 & 12288 \\
\addlinespace
L2 & $10^{-2}$ & 83 & 43 & 47 & 512 & 256 \\
 & $10^{-4}$ & 123 & 65 & 69 & 768 & 768 \\
 & $10^{-6}$ & 169 & 84 & 87 & 768 & 768 \\
 & $10^{-8}$ & 202 & 100 & 103 & 2048 & 3072 \\
\addlinespace
L3 & $10^{-2}$ & 258 & 124 & 148 & 480 & 896 \\
 & $10^{-4}$ & 335 & 176 & 201 & 1024 & 896 \\
 & $10^{-6}$ & 454 & 220 & 246 & 1536 & 2048 \\
 & $10^{-8}$ & 513 & 256 & 285 & 8192 & 12288 \\
\bottomrule
\end{tabular}
\end{table}
%%%
\paragraph{CD against RKC2 and ROCK2.}
CD converges superlinearly in the degree and can take one or two steps of size
$T$ or $T/2$, whereas RKC2 and ROCK2 are of second order in $h$ and must reduce
the step size to gain accuracy.
\begin{itemize}
\item For smooth data and low accuracy, RKC2 and ROCK2 are as efficient as CD or
more efficient.  In L1, RKC2 needs $68$ products for an error of $10^{-2}$ and
$96$ for $10^{-3}$, against $87$ and $107$ for CD including its probe.
\item From an error of $10^{-4}$ on, CD is cheaper, and the advantage grows with
the accuracy in L1 and L3.
\item For rough data of L2 and for operator with a stiff cluster in L3,
CD is cheaper at every accuracy tested.  The errors of RKC2 and ROCK2 stay above $10^{-2}$ until the step is
small enough for the stiff components to decay.
\end{itemize}
%%%%%%%%%%%%%%%
\paragraph{CD against the interval projection.}
 If the step size is free and only single trajectory is needed, it is cheaper than CD, needing between
$51\%\sim 68\%$ of products of CD in Table~\ref{tab:partB-cost}.  If the probe is not counted, CD is slightly cheaper.
%%%
\paragraph{Reuse of the probe.}
When the probe is reused, CD is the cheapest method.  We tested $16$ smooth
initial states, normalized Gaussians with centers drawn from $[0.25,0.75]^2$ and
widths from $[0.12,0.20]$. We fix $h=T/8$, use one probe computed from
the first state, and one polynomial for all states.  For operator of L1 and
${\rm tol}=10^{-4}$, the largest error of CD over the $16$ states was
$4.8\times10^{-7}$ at a total cost of $2971$ products.  To reach the same
accuracy the interval projection needs $3968$ products, ROCK2 $24576$ and RKC2
$32768$.  For the operator of L3 the corresponding numbers are $8131$ for CD,
$9600$ for the interval projection, $20480$ for ROCK2 and $24576$ for RKC2, at an
error of $1.8\times10^{-6}$.

\paragraph{Error control and stability.}
With the practical guidance given in  \eqref{eq:tol-rule}, the final error was below the requested
tolerance in all $250$ CD runs of this section, and for runs with a single
step the computed fit $\varepsilon_{\eta_*}$ of \eqref{eq:fit-and-stability}
equals the final error to within $1\%$ in L1 and L3.  The internal amplification
\eqref{eq:internal-amp} did not exceed $8.7$ for the heat operator and $19.5$
for L3.  The Lanczos approximation of Remark~\ref{cor:full-degree-krylov} needs the fewest products in Figure~\ref{fig:partB-work}, but it requires inner products and a
stored basis.

\subsection{A semilinear problem}
\label{sec:partC}
\begin{figure}[t!]
  \centering
  \includegraphics[width=0.92 \linewidth]{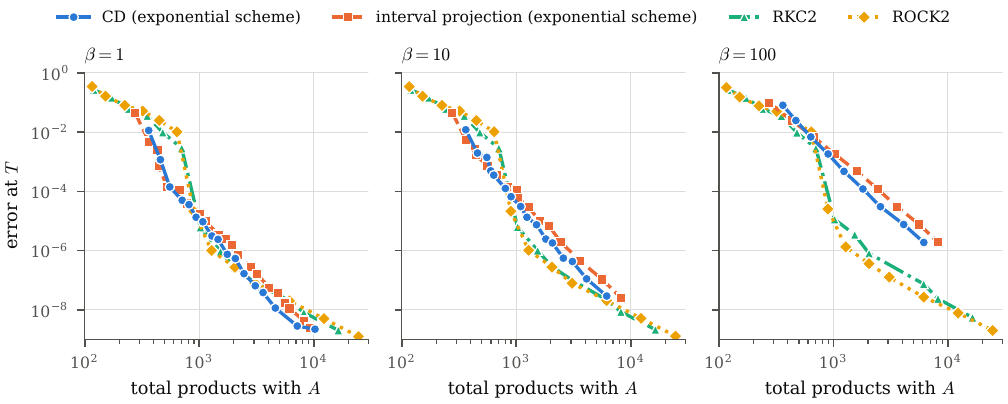}
  \caption{Semilinear problem: error at $T=0.02$ against the total number of
  products with $A$ for three strengths of the nonlinearity.  CD and the interval
  projection are used inside the exponential scheme \eqref{eq:etd2-poly}; the CD
  cost includes the probe.}
  \label{fig:partC-work}
\end{figure}

We test the exponential scheme \eqref{eq:etd2-poly} with the induced
$\phi$-polynomials on
\begin{equation*}
  \partial_tu=\Delta u-\kappa(x)u+\beta u(1-u),
\end{equation*}
on $\Omega = [0, 1]^2$ with
$u\equiv 0$ on $\partial \Omega$, discretized by the 5-point conservative discretization of div(D grad u), and $\kappa(x)$ of L3, the initial state $0.8$ times the unnormalized Gaussian
of L1, $T=0.02$, and $\beta\in\{1,10,100\}$. The reference solution is computed with an implicit Radau method
\cite{lubich1993runge,ostermann2002convergence,scipy_radau_doc} at tolerance
$10^{-12}$.  The propagator $R$ is selected by
Algorithm~\ref{alg:adaptive-polynomial} from a probe on the initial state for CD,
or from the arcsine measure for the interval projection, with
$N\in\{2,4,\ldots,512\}$ and ${\rm tol}\in\{10^{-1},\ldots,10^{-10}\}$.  RKC2 and
ROCK2 are applied to the full right-hand side with the spectral bound
$\Lambda+\beta$.  The results are in Figure~\ref{fig:partC-work} and
Table~\ref{tab:partC}.

\begin{table}[t!]
\centering
\caption{Semilinear problem: smallest number of products with which each method
reaches the given error at $T$.  The first two columns use the scheme
\eqref{eq:etd2-poly}, and the CD cost includes the probe.  A dash means that the
error was not reached with $N = 512$.  The results for $\beta=1$ are shown in
Figure~\ref{fig:partC-work}.}
\label{tab:partC}
\small
\begin{tabular}{@{}llrrrr@{}}
\toprule
$\beta$ & error & CD & interval & RKC2 & ROCK2 \\
\midrule
$10$ & $10^{-2}$ & 458 & 364 & 480 & 896 \\
 & $10^{-3}$ & 598 & 560 & 1024 & 896 \\
 & $10^{-4}$ & 899 & 1024 & 1024 & 896 \\
 & $10^{-5}$ & 1502 & 1600 & 1024 & 1280 \\
 & $10^{-6}$ & 2575 & 3584 & 1536 & 2048 \\
\addlinespace
$100$ & $10^{-2}$ & 635 & 672 & 480 & 896 \\
 & $10^{-3}$ & 1238 & 1600 & 1024 & 896 \\
 & $10^{-4}$ & 2575 & 3584 & 1024 & 896 \\
 & $10^{-5}$ & 4109 & 5632 & 1536 & 1280 \\
 & $10^{-6}$ & -- & -- & 2048 & 2048 \\
\bottomrule
\end{tabular}
\end{table}
%%%
\paragraph{Accuracy of the induced polynomials.}
We reuse one probe that is computed from $u_0$ for all $2N$ actions on the vectors
produced by \eqref{eq:etd2-poly}.  The scheme with the induced polynomials
reproduces the error of the scheme with the exact $\phi$-functions to within
$1\%$ once the tolerance of the polynomial approximation is below $10\%$ of the
time-discretization error, and all runs were stable.  Hence the CD projection is
not the limiting factor. The error is dominated by the second-order exponential
scheme and grows with the strength $\beta$.
%%%
\paragraph{Comparison with RKC2 and ROCK2.}
For every $\beta$ the errors of the classical methods stay above
$2\times10^{-3}$ up to $N=64$.  They drop to
between $6\times10^{-6}$ and $2.5\times10^{-5}$ for $N\ge128$, and from there
they converge at second order with a small error constant.
\begin{itemize}
\item \emph{Weak nonlinearity, moderate accuracy.}  For $\beta=1$ and
$\beta=10$ the exponential scheme with CD reaches an error of $10^{-3}$ at $0.6$
and $0.7$ times the cost of ROCK2, respectively.  At $10^{-4}$ it needs $710$
products for $\beta=1$, which is $0.8$ times the cost of ROCK2, and $899$ for
$\beta=10$, the same as ROCK2.
\item \emph{High accuracy.}  At errors of $10^{-5}$ and $10^{-6}$ the classical
methods are cheaper.  The exponential scheme needs between $1.05\sim 1.14$
times the products of the better classical method for $\beta=1$, and between
$1.5\sim 1.7$ times for $\beta=10$.
\item \emph{Strong nonlinearity.}  For $\beta=100,$ the classical methods are
cheaper at every accuracy of Table~\ref{tab:partC}, and the exponential scheme
does not reach $10^{-6}$ within $512$ steps.
\end{itemize}
Within the exponential scheme, CD needs up to $28\%$ fewer products than the
interval projection for small steps ($N\ge128$), whereas for the largest steps it
costs up to $26\%$ more because of its probe.
\subsection{Summary of the experiments}
\label{sec:numerical-summary}
At a given degree, CD was the most accurate polynomial in every test of
Section~\ref{sec:partA}.  In terms of efficiency, the answer depends on the
problem.
\begin{enumerate}
\item \emph{CD is preferable} for linear problems when the spectrum have structure such as stiff clusters, gaps, outliers; or with rough data or when high accuracy is required; its gain over RKC2 and ROCK2 grows with the accuracy.  The probe pays off when it is reused for several related states or
step sizes; for a single trajectory the probe-free interval projection reaches
the same accuracy with fewer products.
\item \emph{RKC2 and ROCK2 are preferable} for linear problems with smooth data
at low accuracy, and for semilinear problems when the nonlinearity is strong or
high accuracy is required.  In the semilinear case the limitation lies in the
second-order exponential scheme \eqref{eq:etd2-poly}, not in the CD polynomial.
\item \emph{CD and classical methods are comparable} for the weakly nonlinear problem at
errors of $10^{-3}$ to $10^{-4}$, where the exponential scheme with CD needs
between $0.6$ and $1.0$ times the products of the classical methods.
\end{enumerate}
%%%
\section{Conclusions}
\label{sec:conclusions}
An order-constrained polynomial propagator is proposed via a short Lanczos probe, which gives a reusable Jacobi recurrence, a Gaussian quadrature rule for the probe-dependent spectral measure, and the associated Christoffel--Darboux kernel.  The resulting projection approximates $e^{z}$ accurately where the
spectral mass is concentrated. A safety penalty on the scaled spectral interval
bounds the polynomial elsewhere, and contractivity is verified before a polynomial
is accepted.  The global error of the time-stepping scheme is controlled by the
one-step error in the spectral measure of the initial state, so a single probe and
a single computable indicator control a whole trajectory.

The method does not enlarge the stability interval of RKC and ROCK; its gain is
in accuracy at a fixed degree, and for a slow band and a stiff cluster the
required degree is independent of the length of the spectral interval.  The
experiments show when this gain matters.  The CD propagator is preferable for
linear problems when the spectrum or the data have structure, such as stiff
clusters, gaps, outliers or rough data, or when high accuracy is required.  Its advantage over RKC2 and ROCK2 grows with the accuracy.  The probe pays off when it is computed once and reused for several
related states or step sizes; for a single trajectory the probe-free interval
projection reaches the same accuracy with fewer products.  RKC2 and ROCK2 are
preferable for linear problems with smooth data at errors of low accuracy, and for semilinear problems when the nonlinearity is strong or high accuracy is required.  In the semilinear case the limitation lies in the second-order
exponential scheme, whose error grows with the nonlinearity and which needs two
polynomial actions per step, and not in the CD polynomial.  The two approaches
are comparable for a weakly nonlinear problem at errors of $10^{-3}$ to
$10^{-4}$, where the exponential scheme with CD needs between $0.6$ and $1.0$
times the products of the classical methods.

%%%

\section*{Acknowledgment} 
This work was inspired by the talk ``Explicit stabilized implementation of
singly diagonally implicit Runge--Kutta methods'' by Dr Gilles Vilmart and
coauthors at the 2026 International Conference on Scientific Computation and
Differential Equations, and by the helpful discussions that
followed.  We also thank the organizers of the 2026 Conference of the
International Linear Algebra Society, where the discussions
leading to this collaboration took place.
X.~Li was supported in part by NSF grant DMS-2513795.

\section*{Declarations}
\paragraph{Use of AI tools.}
The large language model Claude was used to generate the supplementary Python code and run the numerical experiments of
Section~\ref{sec:numerical-experiments}, to assist in drafting the text, and to
suggest the statements and proofs of Theorem~\ref{thm:apriori-cluster} and
Propositions~\ref{prop:global-error} and~\ref{prop:induced-phi}.  The authors
verified all proofs, code and results and take full responsibility for the content.

\paragraph{Competing Interests.} The authors have no competing interests to declare that are relevant to the content of this article.

\paragraph{Reproducibility.}
The supplementary Python implementation generates every table and figure of
Section~\ref{sec:numerical-experiments} from the fixed random seed $20261113$ \footnote{https://zenodo.org/records/25586810}.

\bibliographystyle{abbrv}
\bibliography{ref}

\end{document}